\documentclass[english,11pt, a4paper]{article}

\title{Harmonic Extension, Bergman projection, and Besov Traces on Bounded Chord-Arc Domains}

\usepackage[T1]{fontenc}

\usepackage[hypertexnames=false]{hyperref}
\usepackage[utf8]{inputenc}

\usepackage{mathtools}
\usepackage{lmodern}
\usepackage{amsthm,amsmath,amsfonts,amssymb}
\usepackage{graphicx}
\usepackage{float}
\usepackage{xcolor}

\usepackage{tikz,placeins,iftex}
\usetikzlibrary{arrows.meta,calc}
\usepackage{enumerate,enumitem}
\usepackage{authblk}
\usepackage{cite}
\usepackage[title,titletoc]{appendix}

\let\OLDthebibliography\thebibliography
\renewcommand\thebibliography[1]{
  \OLDthebibliography{#1}
  \setlength{\parskip}{0pt}
  \setlength{\itemsep}{0pt plus 0.3ex}
}

\usepackage[activate={true,nocompatibility},final,tracking=true,kerning=true,spacing=false,factor=1100,stretch=15,shrink=15]{microtype}

\ifXeTeX
  \microtypesetup{expansion=false,tracking=false,kerning=false}
\fi

\allowdisplaybreaks

\makeatletter

\numberwithin{equation}{section}

\theoremstyle{plain}
\newtheorem{theorem}{Main Theorem}
\newtheorem{theo}{\protect\theoremname}
  \theoremstyle{plain}
  \newtheorem{lemma}[theo]{\protect\lemmaname}
    \newtheorem{prop}[theo]{\protect\propname}

\numberwithin{theo}{section}

\makeatother

\usepackage{babel}
\providecommand{\propname}{Proposition}

\providecommand{\lemmaname}{Lemma}
\providecommand{\theoremname}{Theorem}

\hypersetup{
    colorlinks=true,
    allcolors=black, 
    linktoc=all 
}

 \author{
 Huaying Wei\thanks{Center for Applied Mathematics, Tianjin University, 92 Weijin Road, Tianjin 300072, P.R. China, email: \href{mailto:hywei@tju.edu.cn}{\nolinkurl{hywei@tju.edu.cn}} } \, and Michel Zinsmeister\thanks{Institut Denis Poisson,  Orl\'eans, 45067,  France, email: \href{mailto:zins@univ-orleans.fr}{\nolinkurl{zins@univ-orleans.fr}}}}
 \date{}

\hypersetup{pdftitle={Harmonic Extension and Besov Traces on Bounded Chord-Arc Domains},pdfauthor={Huaying Wei and Michel Zinsmeister}}

\newcommand{\D}{\mathbb D}
\newcommand{\T}{\mathbb T}
\newcommand{\C}{\mathbb C}
\newcommand{\R}{\mathbb R}
\newcommand{\Berg}{\mathbf B}
\newcommand{\E}{\mathcal E}
\newcommand{\calS}{\mathcal S}

\newcommand{\av}[2]{\left\langle #1\right\rangle_{#2}}
\DeclareMathOperator{\dist}{dist}

\DeclareMathOperator{\Tr}{Tr}
\DeclareMathOperator{\Aut}{Aut}
\newcommand{\dz}{\partial_z}
\definecolor{BergPanelInk}{HTML}{151515}
\definecolor{BergPanelGray}{HTML}{EEEEEE}
\definecolor{BergPanelMint}{HTML}{C1C1C1}
\definecolor{BergPanelGreen}{HTML}{333333}
\definecolor{BergPanelRust}{HTML}{181818}
\tikzset{Berg chart/.style={x=5.8cm,y=5.15cm,line cap=round,line join=round,
  every node/.style={font=\small,text=BergPanelInk}},
  Berg sufficient/.style={draw=BergPanelGreen,line width=.85pt,
       dash pattern=on 2.2pt off 1.6pt}}
\newcommand{\BergStripFill}[1]{%
  \fill[#1] (0,0)--(.5,0)--(1,.5)--(1,1)--(.5,1)--(0,.5)--cycle;}
\newcommand{\BergChartAxes}{%
  \draw[BergPanelInk!40,densely dotted] (0,1)--(1,1)--(1,0);
  \draw[->,BergPanelInk,thin] (-.018,0)--(1.105,0)
       node[anchor=west,inner sep=1pt] {$x=1/p$};
  \draw[->,BergPanelInk,thin] (0,-.018)--(0,1.105)
       node[anchor=south,inner sep=1pt] {$s$};
  \node[anchor=north east,inner sep=2pt] at (0,0) {$0$};
  \foreach \val/\lab in {.25/{\frac14},.5/{\frac12},.75/{\frac34},1/1}{%
    \draw[BergPanelInk,thin] (\val,0)--++(0,-.013)
       node[anchor=north,inner sep=1.5pt] {$\lab$};
    \draw[BergPanelInk,thin] (0,\val)--++(-.012,0)
       node[anchor=east,inner sep=2pt] {$\lab$};}}
\newcommand{\RadialFigure}{%
  \begin{tikzpicture}[Berg chart]
    \BergStripFill{BergPanelMint}
    \draw[BergPanelGreen,line width=1pt] (0,.5)--(.5,1) (.5,0)--(1,.5);
    \draw[BergPanelInk!40,densely dotted] (0,0)--(1,1);
    \BergChartAxes
    \foreach \pt in {(0,.5),(.5,1),(.5,0),(1,.5)}{%
       \draw[BergPanelGreen,fill=white,line width=.7pt] \pt circle[radius=1.65pt];}
  \end{tikzpicture}}
\newcommand{\PolygonFigure}{%
  \begin{tikzpicture}[Berg chart]
    \BergStripFill{BergPanelGray}
    \fill[BergPanelMint] (0,0)--(.75,.25)--(1,.5)--(1,1)
       --(.25,.75)--(0,.5)--cycle;
    \draw[Berg sufficient] (0,.5)--(.25,.75)--(1,1)
        (0,0)--(.75,.25)--(1,.5);
    \draw[BergPanelInk!52,densely dotted] (0,0)--(1,1);
    \draw[BergPanelInk,line width=.95pt] (.25,.75)--(.75,.25);
    \foreach \pt in {(.25,.75),(.75,.25)}{%
      \draw[BergPanelInk,fill=white,line width=.75pt] \pt circle[radius=1.8pt];}
    \BergChartAxes
  \end{tikzpicture}}
\newcommand{\SpectrumFigure}{%
  \begin{tikzpicture}[Berg chart]
    \BergStripFill{BergPanelGray}
        \fill[BergPanelMint] (0,.5)--(.25,.75)
      --plot[variable=\u,domain=.5:1,samples=39] ({\u*\u},{2*\u-\u*\u})
      --(1,.5)--(.75,.25)
      --plot[variable=\u,domain=.5:1,samples=39] ({1-\u*\u},{1-2*\u+\u*\u})
      --cycle;
    \draw[BergPanelGreen,line width=.9pt] (0,.5)--(.25,.75)
      --plot[variable=\u,domain=.5:1,samples=39] ({\u*\u},{2*\u-\u*\u});
    \draw[BergPanelGreen,line width=.9pt] (1,.5)--(.75,.25)
      --plot[variable=\u,domain=.5:1,samples=39] ({1-\u*\u},{1-2*\u+\u*\u});
    \draw[BergPanelInk!40,densely dotted] (.5,0)--(.5,1);
    \foreach \ordinate in {.02,.98}{%
      \draw[BergPanelRust,line width=1pt] (.5,\ordinate)++(-1.9pt,-1.9pt)--++(3.8pt,3.8pt)
          (.5,\ordinate)++(-1.9pt,1.9pt)--++(3.8pt,-3.8pt);}
    \BergChartAxes
  \end{tikzpicture}}

\begin{document}
\maketitle

\begin{abstract}
Let \(\Omega\) be the bounded interior of a Jordan curve \(\Gamma\).
We ask when the energy
\(\iint_\Omega|\nabla u|^p\dist(\cdot,\Gamma)^{(1-s)p-1}\,dA\)
of a harmonic extension is bounded by a constant times the energy of
every extension of the same boundary function. We call this the
almost-Dirichlet principle. We relate it to Brennan's theorem and to the
B\'ekoll\'e--Bonami criterion for boundedness of the Bergman projection.
In the unweighted case \(s=1-1/p\), the estimate holds with a common
constant over all bounded Jordan domains precisely when \(4/3<p<4\).
Using bounds for the universal integral means spectrum, we obtain an
explicit open band in the parameter square \((1/p,s)\in(0,1)^2\).
Throughout this band the principle holds on every bounded Jordan domain
with a constant depending only on \(p,s\). On each bounded quasidisk the
estimate also holds on the edges of the band, with a constant that may
depend on the domain. For chord-arc boundaries this gives a
characterization of the harmonic traces by boundary Besov spaces
throughout the closed band. We construct a bounded chord-arc domain on
which the upper trace estimate fails at \(p=2\) for both \(s=1/50\) and
\(s=49/50\). Both pairs lie in the range previously obtained for
radial-Lipschitz domains.


\end{abstract}

\section*{AI disclosure}
An AI assistant developed by OpenAI made two central contributions to
this paper. It proposed using the Bergman projection to study the
weighted energy of harmonic extensions and constructed the counterexample
in Section~\ref{sec:strict}. We also used the assistant to revise the
exposition, check the references, and prepare the parameter diagrams.

\section{Introduction and statement of the results}\label{sec:intro}
\subsection{The almost-Dirichlet principle}
Throughout this paper \(\D\) is the unit disk, \(\T=\partial\D\), and
every domain on which we study a Bergman projection or a harmonic trace
is a bounded plane domain. For the trace problem, let \(\Gamma\) be a
Jordan curve and let \(\Omega\) be its bounded complementary component.
We write \(\delta(w)=\dist(w,\Gamma)\), and \(dA\) denotes Euclidean
area. For a continuous function \(f\) on \(\Gamma\), let \(H_\Omega f\)
denote its harmonic extension to \(\Omega\). By Carath\'eodory's theorem
it is obtained from the Poisson integral on \(\D\) by a conformal change
of variables.

The classical Dirichlet principle says that \(H_\Omega f\) minimizes
the Dirichlet energy among extensions of \(f\). In particular this result implies that if the Dirichlet energy of $f$ is infinite then the same is true for every extension. On \(\T\), Douglas \cite{Douglas} characterized boundary functions with finite Dirichlet energy as the set of $f\in L^2(\mathbb T)$ such that
$$\iint_{\mathbb T\times\mathbb T}\frac{|f(z)-f(\zeta)|^2}{|z-\zeta|^2}|dz||d\zeta|<\infty,$$
which is, in modern language, the Besov-Sobolev space $B_{2,2}^{1/2}(\mathbb T)$.
We consider the corresponding question for
\(1<p<\infty\) and \(0<s<1\). Put \(\alpha=(1-s)p-1\) and define
\begin{equation}\label{eq:energy}
 \E_{s,p;\Omega}(F)^p
 =\iint_\Omega|\nabla F(w)|^p\delta(w)^\alpha\,dA(w).
\end{equation}
We say that \(\Omega\) satisfies the \emph{almost-Dirichlet principle}
at \((p,s)\) if there exists a constant \(C\) such that
\begin{equation}\label{eq:AD}
 \E_{s,p;\Omega}(H_\Omega f)\le C\,\E_{s,p;\Omega}(F),
 \qquad f=F|_\Gamma ,
\end{equation}
for every \(F\in C(\overline\Omega)\cap W^{1,p}_{\rm loc}(\Omega)\)
with finite energy. It suffices to consider real functions, since the
estimate then applies to the real and imaginary parts of a complex
function. At \(s=1-1/p\) the weight in \eqref{eq:energy} is one.
For \(p=2\) and \(s=1/2\), the Dirichlet principle gives \(C=1\).

Suppose now that \(\Gamma\) is rectifiable. We equip
\(B^s_{p,p}(\Gamma)\) with the seminorm
\begin{equation}\label{eq:besov}
 [f]_{B^s_{p,p}(\Gamma)}^p
 =\int_\Gamma\int_\Gamma
   \frac{|f(a)-f(b)|^p}{|a-b|^{1+sp}}\,|da|\,|db|.
\end{equation}
The space consists of the functions in \(L^p(\Gamma,|dz|)\) for which
\eqref{eq:besov} is finite. We write \(\mathcal B^s_{p,p}(\Omega)\) for
the harmonic functions of finite energy \eqref{eq:energy}. We identify
functions differing by a constant when comparing seminorms.

If $S$ is a bi-Lipschitz homeomorphism of the plane, we see that the map $f\mapsto f\circ S$ is an isomorphism from $B_{p,p}^s(S(\mathbb T))$ onto
$B_{p,p}^s(\mathbb T)$. The \emph{chord-arc} curves are  the bi-Lipschitz images of the unit circle.  Geometrically, by \cite{Tukia}, a Jordan curve is \emph{chord-arc} if the length of the shorter
subarc joining \(a,b\in\Gamma\) is at most \(K|a-b|\), for some \(K\)
independent of \(a,b\).  Transferring the weighted trace and extension theorem for the disk to \(\Omega\) gives
\begin{equation}\label{eq:quotient}
 [f]_{B^s_{p,p}(\Gamma)}
 \asymp_{\Gamma,p,s}\inf_{\Tr F=f}\E_{s,p;\Omega}(F).
\end{equation}
Here the infimum is over weighted Sobolev extensions. For Lipschitz
data a continuous extension realizes this comparison up to a constant
\cite[\S\S 2--3 and Appendix~A]{WZ}. Since such data are dense in
\(B^s_{p,p}(\Gamma)\), the question on a chord-arc curve is whether the
harmonic extension satisfies the upper bound in \eqref{eq:quotient}.
The identification of its Sobolev trace is given in Section~\ref{sec:harmonic}.

\subsection{Statement of the main results}
Put \(x=1/p\). In the following statement the comparison constants may
depend on \(\Gamma,p,s\).

\begin{theorem}\label{main:interior}
Let \(\Gamma\) be a chord-arc curve with bounded interior \(\Omega\).
Put \(L(x)=1-U(1-x)\), where
\[
 U(x)=
 \begin{cases}
 x+\tfrac12,&0<x\le\tfrac14,\\
 2\sqrt{x}-x,&\tfrac14<x<1 .
 \end{cases}
\]
If \(L(x)\le s\le U(x)\), then
\[
 \Tr_\Gamma\mathcal B^s_{p,p}(\Omega)=B^s_{p,p}(\Gamma),
 \qquad
 \E_{s,p;\Omega}(H_\Omega f)\asymp_{\Gamma,p,s}
 [f]_{B^s_{p,p}(\Gamma)}.
\]
There exists a bounded chord-arc domain on which the upper estimate
fails both for \(p=2,\ s=49/50\) and for \(p=2,\ s=1/50\).
\end{theorem}

For comparison, on each radial-Lipschitz interior the trace identity
holds whenever \(|s-x|\le1/2\). The two pairs in Main
Theorem~\ref{main:interior} lie strictly inside this strip. The
sufficient band above therefore leaves a question about chord-arc
curves even on the line \(p=2\).

The proof is based on the Bergman projection. In
Sections~\ref{sec:transfer}--\ref{sec:harmonic} we characterize
\eqref{eq:AD} on a chord-arc domain by two weighted integral conditions
on its Riemann map. The conditions are interchanged by
\((x,s)\mapsto(1-x,1-s)\). In Section~\ref{sec:brennan} we show that on
the unweighted line a common constant in \eqref{eq:AD} exists for all
bounded Jordan domains precisely when \(4/3<p<4\).
Section~\ref{sec:regions} proves the positive assertion of Main
Theorem~\ref{main:interior}, and Section~\ref{sec:strict} constructs the
domain giving both failures.

\subsection{The integral means spectrum }
Brennan's question concerns the integrability of the derivative of a
conformal map from a simply connected domain onto \(\D\)
\cite{Brennan,OA,BIPS}. We first consider it for a single bounded
domain, before turning to estimates independent of the domain.
Write \(\calS\) (resp \(\calS_b\)) for the univalent functions (resp bounded univalent functions) on \(\D\)
normalized by \(f(0)=0\), \(f'(0)=1\). For \(t\in\R\), put
\begin{equation}\label{eq:bounded-spectrum}
 \begin{aligned}
 I_t(r;f)&=\int_0^{2\pi}|f'(re^{i\theta})|^t\,d\theta,\\
 \beta_f(t)&=\limsup_{r\uparrow1}
       \frac{\log I_t(r;f)}{\log(1/(1-r))},
 & B(t)&=\sup_{f\in\calS}\beta_f(t)\; (\mathrm{resp}\, B_b(t)=\sup_{f\in\calS_b}\beta_f(t)).
 \end{aligned}
\end{equation} Affine normalization leaves
\(\beta_f(t)\) unchanged. Kraetzer \cite{Kraetzer} conjectured the
quadratic formula on \([-2,2]\). The upper bound proved by Binder,
Ivrii, Prause and Smirnov \cite[Theorem~1.1]{BIPS} reads
\begin{equation}\label{eq:quadratic}
 B_b(t)\le \frac{t^2}{4},\qquad -2\le t\le 2.
\end{equation}
Their inequality is strict for \(0<|t|<2\). Makarov's identity
\cite[Theorem~5.4]{Mak} relates the two spectra by
\[
 B(t)=\max\{B_b(t),\,3t-1\}.
\]

\begin{prop}\label{prop:single}
Let \(f:\D\to\Omega\) be a conformal map onto a bounded simply connected
domain. If \(-2<t<2\) and \(1+\beta>t^2/4\), then
\[
 \iint_\D(1-|z|)^\beta |f'(z)|^t\,dA(z)<\infty .
\]
For \(0<|t|<2\) the same conclusion holds when \(1+\beta=t^2/4\).
In particular, \(g=f^{-1}\) satisfies \(g'\in L^q(\Omega)\) for
every \(0<q<4\). The exponent \(4\) can fail on a bounded Jordan domain.
\end{prop}
\begin{proof}
In either case \(\beta_f(t)<1+\beta\). Choose \(\lambda\) between
these two numbers. By \eqref{eq:bounded-spectrum},
\(I_t(r;f)\le(1-r)^{-\lambda}\) for \(r\) sufficiently close to one.
Integration in polar coordinates gives the first assertion, since
\(\beta-\lambda>-1\). Taking \(t=2-q\) and \(\beta=0\) gives
\[
 \iint_\Omega|g'(w)|^q\,dA(w)=\iint_\D |f'(z)|^{2-q}\,dA(z)<\infty .
\]
For sharpness consider \(f_0(z)=z+z^2/2\). It is one-to-one on the
closed disk, since \(f_0(z)=f_0(w)\) with \(z\ne w\) would give
\(z+w=-2\). Its image of \(\D\) is thus a bounded Jordan domain.
As \(f_0'(z)=1+z\), the integral for \(q=4\) contains the integral of
\(|1+z|^{-2}\) over an interior sector at \(-1\), which diverges.
\end{proof}

The choice of radius beyond which \(I_t(r;f)\le(1-r)^{-\lambda}\)
holds can depend on \(f\). This matters even if the domain is the disk
and only the base point of its Riemann map varies. Indeed, for \(0<a<1\)
take \(\sigma_a(z)=(z+a)/(1+az)\). Its affine normalization is
\(h_a(z)=z/(1+az)\), and direct integration gives
\begin{equation}\label{eq:disk-family}
 I_1(r;h_a)=\int_0^{2\pi}\frac{d\theta}{|1+ar e^{i\theta}|^2}
 =\frac{2\pi}{1-a^2r^2},\qquad
 \sup_{0<a<1} I_1(r;h_a)=\frac{2\pi}{1-r^2}.
\end{equation}
For each fixed \(a\), the mean \(I_1(r;h_a)\) stays bounded as
\(r\uparrow1\), so \(\beta_{h_a}(1)=0\). Taking the supremum over \(a\)
first gives \(2\pi/(1-r^2)\), which grows with exponent one.
The estimate for \(B_b(1)\) bounds the growth exponent of each bounded
map. For the Bergman projection we need an integral estimate uniform in
the choice of base point. We obtain it in Section~\ref{sec:regions}.
\section{Conformal transfer of the Bergman projection}\label{sec:transfer}

Let \(\Omega\) be a bounded simply connected domain and let
\(\phi:\D\to\Omega\) be a Riemann map. We denote by \(A^2(\Omega)\) the
space of holomorphic functions on \(\Omega\) that belong to \(L^2(\Omega,dA)\).
This is a closed subspace. Indeed, the mean-value inequality shows that an
\(L^2\)-Cauchy sequence in \(A^2(\Omega)\) converges uniformly on compact
subsets of \(\Omega\). Its holomorphic limit agrees almost everywhere
with its \(L^2\) limit. We denote the orthogonal projection of
\(L^2(\Omega)\) onto \(A^2(\Omega)\) by \(\Berg_\Omega\).

To pass from \(\Omega\) to the disk, set
\[
 T_\phi u=(u\circ\phi)\phi',\qquad
 T_\phi^{-1}v=(v/\phi')\circ\phi^{-1}.
\]
Since the Jacobian of \(\phi\) is \(|\phi'|^2\), \(T_\phi\) is unitary
from \(L^2(\Omega)\) onto \(L^2(\D)\), and it maps \(A^2(\Omega)\) onto
\(A^2(\D)\). It therefore takes the orthogonal decomposition of \(u\)
into the corresponding decomposition of \(T_\phi u\). In particular,
\(T_\phi\Berg_\Omega=\Berg_\D T_\phi\).

Now let \(1<p<\infty\) and let \(\omega\) be a positive, locally integrable
weight on \(\Omega\). Define
\begin{equation}\label{eq:transfer}
 w(z)=\omega(\phi(z))|\phi'(z)|^{2-p}.
\end{equation}
By a change of variables,
\[
 \int_\D|T_\phi u|^p w\,dA
 =\int_\D |u\circ\phi|^p(\omega\circ\phi)|\phi'|^2\,dA
 =\int_\Omega|u|^p\omega\,dA.
\]
Applying this identity to \(u\) and to \(\Berg_\Omega u\), first on the
intersection with \(L^2\), gives
\[
 \|\Berg_\Omega\|_{L^p(\Omega,\omega\,dA)\to L^p(\Omega,\omega\,dA)}
 =\|\Berg_\D\|_{L^p(\D,w\,dA)\to L^p(\D,w\,dA)}.
\]
Both intersections are dense in their respective weighted spaces.
Thus a bounded extension exists on either side if and only if it exists
on the other \cite[Theorem~4]{CM}, \cite[\S1]{GW}.

We recall the criterion for the disk. For an arc \(I\subset\T\) of
normalized length \(h=\ell(I)/(2\pi)>0\), put
\[
 Q_I=\{r\xi:\xi\in I,\ 1-h\le r<1\},\qquad
 \av{v}{Q}=\frac1{|Q|}\int_Q v\,dA.
\]
We allow \(I=\T\), in which case \(Q_I=\D\). By the B\'ekoll\'e--Bonami
theorem \cite{BB}, the disk projection extends boundedly on
\(L^p(\D,w\,dA)\) if and only if
\begin{equation}\label{eq:bb}
 [w]_{B_p}:=\sup_{I\subset\T}
   \av{w}{Q_I}\av{w^{-1/(p-1)}}{Q_I}^{p-1}<\infty.
\end{equation}
We will also use its quantitative form \cite[(1.3)]{GW},
\[
 [w]_{B_p}^{1/(2p)}
 \lesssim_p\|\Berg_\D\|_{L^p(w)\to L^p(w)}
 \lesssim_p [w]_{B_p}^{\max\{1,1/(p-1)\}}.
\]
Throughout, \(\Berg_\D\) is the ordinary area projection. If
\(p'=p/(p-1)\), the definition gives
\([w^{-1/(p-1)}]_{B_{p'}}=[w]_{B_p}^{1/(p-1)}\).

\section{Distance weights and two moments of the Riemann map}\label{sec:weights}

Write \(d(z)=1-|z|\) and take \(\omega(w)=\delta(w)^\alpha\), where
\(\alpha=(1-s)p-1\). Koebe's quarter theorem gives
\(\delta(\phi(z))\asymp d(z)|\phi'(z)|\), with absolute comparison
constants. It follows that \(w\) in \eqref{eq:transfer} is comparable to
\begin{equation}\label{eq:W}
 W(z)=d(z)^\alpha|\phi'(z)|^t,\qquad t=2-p+\alpha=1-sp.
\end{equation}
Set \(\alpha_*=-\alpha/(p-1)\) and \(t_*=-t/(p-1)=1-(1-s)p'\).
Then \(W^{-1/(p-1)}=d^{\alpha_*}|\phi'|^{t_*}\).
For a bounded univalent map \(g\) on \(\D\), define its normalized moment by
\[
 \mathcal M(e,\beta;g)
 =\int_\D d(z)^\beta
       \left|\frac{g'(z)}{g'(0)}\right|^e\,dA(z).
\]
The following criterion requires a bound for all choices of the point
of \(\Omega\) corresponding to \(0\).

\begin{theo}\label{thm:orbit}
Let \(\phi:\D\to\Omega\) map conformally onto a bounded simply connected
domain. The following conditions are equivalent.
\begin{enumerate}[label=\textup{(\roman*)}]
\item The projection \(\Berg_\Omega\) extends boundedly on \(L^p(\Omega,\delta^\alpha dA)\).
\item \(W\in B_p\).
\item Both normalized moments satisfy
\begin{equation}\label{eq:orbit}
 \sup_{\sigma\in\Aut(\D)}\mathcal M(t,\alpha;\phi\circ\sigma)<\infty,
 \qquad
 \sup_{\sigma\in\Aut(\D)}\mathcal M(t_*,\alpha_*;\phi\circ\sigma)<\infty .
\end{equation}
\end{enumerate}
\end{theo}

\begin{proof}
The equivalence of \textup{(i)} and \textup{(ii)} follows from
\eqref{eq:transfer}--\eqref{eq:W}. Suppose first that \textup{(iii)}
holds. Let \(\xi\) be the midpoint of an arc \(I\) of normalized length
\(h\), put \(a=(1-h)\xi\), and take the disk involution
\(\sigma(z)=(a-z)/(1-\bar a z)\). For \(z\in Q_I\), one has
\(|1-\bar a z|\asymp h\) and \(|\sigma'(z)|\asymp h^{-1}\).
Writing \(\eta=\sigma(z)\), we obtain
\[
 |\sigma'(\eta)|\asymp h,\qquad
 d(z)\asymp h\,d(\eta),
\]
where the second comparison follows from
\(1-|\sigma(\eta)|^2=(1-|\eta|^2)|\sigma'(\eta)|\).
Since \(|Q_I|\asymp h^2\), a change of variables gives
\begin{align*}
 \av{d^\beta|\phi'|^e}{Q_I}
 &\lesssim h^{\beta-e}\int_{\sigma(Q_I)}
         d(\eta)^\beta|(\phi\circ\sigma)'(\eta)|^e\,dA(\eta)\\
 &\lesssim h^\beta|\phi'(a)|^e\,\mathcal M(e,\beta;\phi\circ\sigma).
\end{align*}
Here we used \(|(\phi\circ\sigma)'(0)|=(1-|a|^2)|\phi'(a)|\).
These comparisons include \(I=\T\). Apply the last inequality first to
\((t,\alpha)\), then to \((t_*,\alpha_*)\). Since
\(\alpha+(p-1)\alpha_*=t+(p-1)t_*=0\), both scale factors cancel in
\eqref{eq:bb}. This proves \textup{(ii)}.

Conversely, let \(K\) be the projection norm in \textup{(i)} and fix
\(\sigma\in\Aut(\D)\). With \(g=\phi\circ\sigma\), the exact weight
in \eqref{eq:transfer} gives disk projection norm \(K\). Replacing this
weight by \(V=d^\alpha|g'|^t\) changes the norm by at most a factor
depending on \(p,\alpha\). We test on \(E=\{|\eta|<1/2\}\). The disk
Bergman kernel and the mean-value property give
\[
 \Berg_\D\mathbf1_E(z)=\frac1\pi\int_E
        \frac{dA(\eta)}{(1-z\bar\eta)^2}=\frac14,\qquad z\in\D.
\]
On \(E\), Koebe distortion gives
\(4/27\le |g'(\eta)/g'(0)|\le12\). Consequently
\[
 4^{-p}\int_\D V\,dA\lesssim_{p,\alpha} K^p\int_E V\,dA
       \lesssim_{p,\alpha}K^p|g'(0)|^t.
\]
Division by \(|g'(0)|^t\) and the supremum over \(\sigma\) give the first
bound in \eqref{eq:orbit}. Under the pairing \(\int_\Omega u\bar v\,dA\),
the dual of \(L^p(\delta^\alpha dA)\) is
\(L^{p'}(\delta^{\alpha_*}dA)\). Self-adjointness on \(L^2\) identifies
the adjoint of the bounded extension with the Bergman projection on this
dual space, first on its intersection with \(L^2\) and then by density.
Its norm is again \(K\). Repeating the test at \(p'\) gives the second bound.
\end{proof}

\section{Harmonic extension and the almost-Dirichlet principle}\label{sec:harmonic}

We first relate the derivative of the Poisson extension on the disk to
the Bergman projection of the derivative of a competitor.

\begin{lemma}\label{lem:disk}
Suppose that \(V\in C(\overline\D)\cap W^{1,1}(\D)\) and let \(U\) be the
Poisson extension of \(V|_\T\). Then, with \(\dz=(\partial_x-i\partial_y)/2\),
\begin{equation}\label{eq:disk-id}
 \dz U(z)=\frac1\pi\int_\D
       \frac{\partial_\zeta V(\zeta)}{(1-z\bar\zeta)^2}\,dA(\zeta),
       \qquad z\in\D .
\end{equation}
If \(w\in B_p\) and \(\nabla V\in L^p(\D,w\,dA)\), the right-hand side
is \(\Berg_\D(\dz V)\). For real \(V\) we therefore have
\[
 \|\nabla U\|_{L^p(w)}
 \le\|\Berg_\D\|_{L^p(w)\to L^p(w)}\|\nabla V\|_{L^p(w)}.
\]
\end{lemma}

\begin{proof}
Fix \(z\in\D\). Since \((1-z\bar\zeta)^{-2}\) is antiholomorphic in
\(\zeta\), Cauchy--Green on the disk of radius \(r<1\) gives
\[
 \frac1\pi\int_{|\zeta|<r}\frac{\partial_\zeta V(\zeta)}
                     {(1-z\bar\zeta)^2}\,dA(\zeta)
 =\frac1{2\pi}\int_0^{2\pi}
       \frac{V(re^{i\theta})\,r e^{-i\theta}}
            {(1-zr e^{-i\theta})^2}\,d\theta .
\]
Smooth approximation on compact subdisks justifies this identity for
almost every \(r\). As \(r\uparrow1\), the left-hand side converges
by integrability of \(\nabla V\). On the right, continuity on
\(\overline\D\) and differentiation of the Poisson kernel identify the
limit with \(\dz U(z)\).

If \(w\in B_p\), using \(I=\T\) in \eqref{eq:bb} gives
\(\int_\D w^{-1/(p-1)}\,dA<\infty\). Thus \(L^p(w)\subset L^1(dA)\)
by H\"older's inequality. Approximation by bounded functions of compact
support now identifies the extended projection with the integral in
\eqref{eq:disk-id}: the kernel is bounded for each fixed \(z\), and
convergence in the weighted norm gives convergence almost everywhere
along a subsequence. Finally, \(|\nabla V|=2|\dz V|\) for real \(V\),
and the same identity holds for \(U\).
\end{proof}

\begin{theo}\label{thm:weighted}
Let \(\Omega\) be a bounded Jordan domain. If \(W\in B_p\), then
\eqref{eq:AD} holds. Conversely, if \(\delta^\alpha|_\Omega\) extends
to an \(A_p(\C)\) weight, \eqref{eq:AD} implies \(W\in B_p\).
In particular, for the interior of a bounded chord-arc curve,
\eqref{eq:AD}, boundedness of \(\Berg_\Omega\) on
\(L^p(\Omega,\delta^\alpha dA)\), and \eqref{eq:orbit} are equivalent.
On such a domain \eqref{eq:AD} holds at \((p,s)\) if and only if it
holds at \((p',1-s)\).
\end{theo}

\begin{proof}
Suppose \(W\in B_p\), and put \(w=(\delta^\alpha\circ\phi)|\phi'|^{2-p}\).
Given a real competitor \(F\) with boundary values \(f\), write
\(V=F\circ\phi\). By Carath\'eodory's theorem \(V\in C(\overline\D)\),
and conformality gives
\[
 \int_\D|\nabla V|^p w\,dA=\int_\Omega|\nabla F|^p\delta^\alpha\,dA.
\]
Since \(w\asymp W\), the embedding \(L^p(w)\subset L^1(dA)\) from the
preceding proof yields \(V\in W^{1,1}(\D)\). Its Poisson extension is
\((H_\Omega f)\circ\phi\). Lemma~\ref{lem:disk} and a second change of
variables give \eqref{eq:AD}.

For the converse let \(\widetilde\omega\in A_p(\C)\) agree with
\(\delta^\alpha\) on \(\Omega\). For \(k\in C_c^\infty(\Omega)\),
extend \(k\) by zero and form the potential
\[
 F(z)=\frac1\pi\int_\C\frac{k(\eta)}{\bar z-\bar\eta}\,dA(\eta).
\]
Then \(\dz F=k\) and \(\partial_{\bar z}F\) is the conjugate Beurling
transform of \(k\). The weighted singular integral estimate \cite{CF} gives
\[
 \|\nabla F\|_{L^p(\C,\widetilde\omega\,dA)}
 \lesssim_{p,[\widetilde\omega]_{A_p}}\|k\|_{L^p(\Omega,\delta^\alpha dA)} .
\]
Write \(H=H_\Omega(F|_\Gamma)\). The potential \(F\) is smooth and has
finite Dirichlet energy on \(\Omega\), so the calculation in
\eqref{eq:disk-id} also holds in the ordinary \(L^2\) spaces. Thus
\[
 T_\phi(\dz H)=\Berg_\D(T_\phi(\dz F))=T_\phi(\Berg_\Omega k).
\]
Applying \eqref{eq:AD} to the real and imaginary parts of \(F\), we obtain
\[
 \|\Berg_\Omega k\|_{L^p(\delta^\alpha)}
 \lesssim\|\nabla H\|_{L^p(\delta^\alpha)}
 \lesssim\|\nabla F\|_{L^p(\delta^\alpha)}
 \lesssim\|k\|_{L^p(\delta^\alpha)}.
\]
Density gives the bounded extension, and Theorem~\ref{thm:orbit} gives
\(W\in B_p\). For a chord-arc curve \(\Gamma\), Ahlfors \(1\)-regularity
implies \(\dist(\cdot,\Gamma)^\alpha\in A_p(\C)\) for
\(-1<\alpha<p-1\) \cite[Corollary~3.8]{Dyda}. This interval contains
all the powers \(\alpha=(1-s)p-1\) under consideration.
Finally \(W^{-1/(p-1)}\) is the weight corresponding to \((p',1-s)\).
The duality following \eqref{eq:bb} proves the last assertion.
\end{proof}

\paragraph{Identification of the harmonic trace.}
We give the details identifying the trace with the boundary values of the
Poisson extension on a chord-arc interior. Suppose \(W\in B_p\) and let
\(u\) be harmonic with \(\E_{s,p;\Omega}(u)<\infty\). As in the proof
of Corollary~3.2 of \cite{WZ}, extend \(u\) to
\(\widetilde u\in\dot W^{1,p}(\C,\delta^\alpha)\), where
\(\delta(z)=\dist(z,\Gamma)\) on the plane. Since
\(\delta^\alpha\in A_p(\C)\), convolution with a standard mollifier
approximates \(\nabla\widetilde u\) in \(L^p(\C,\delta^\alpha dA)\).
Indeed, the mollifications converge almost everywhere and are dominated
by a constant times the Hardy--Littlewood maximal function of
\(|\nabla\widetilde u|\), which belongs to this weighted space.
Restrict the mollifications of \(\widetilde u\) to \(\Omega\) and choose
their additive constants so that their averages on a fixed interior disk
agree with that of \(u\). The resulting smooth functions \(F_j\) satisfy
\(\nabla F_j\to\nabla u\) in \(L^p(\Omega,\delta^\alpha dA)\).
By the change of variables above and H\"older's inequality,
\(\nabla(F_j\circ\phi)\to\nabla(u\circ\phi)\) in \(L^1(\D)\).
Local convergence and Poincar\'e's inequality with an interior average
give convergence in \(W^{1,1}(\D)\). In particular, the boundary traces
of \(F_j\circ\phi\) converge in \(L^1(\T)\). The boundary traces of
\(F_j\) also converge to \(\Tr u\) in the Besov norm, after fixing constants.
Since arclength and harmonic measure on a rectifiable Jordan curve are
mutually absolutely continuous, taking subsequences shows that the disk
trace of \(u\circ\phi\) agrees with \((\Tr u)\circ\phi\) almost everywhere.
The radial restrictions of a harmonic \(W^{1,1}(\D)\) function converge
in \(L^1(\T)\) to its trace. The Poisson formula on \(r\D\), followed
by \(r\uparrow1\), proves that the function is the Poisson extension of
that trace. This gives uniqueness.

Conversely, to identify the Poisson extension for general Besov data,
take a bi-Lipschitz map \(L:\overline\D\to\overline\Omega\) as in
\eqref{eq:quotient}. For Lipschitz \(f\) on \(\Gamma\) set
\(F=(H_\D(f\circ L))\circ L^{-1}\) and \(V=F\circ\phi\).
The disk trace estimate and change of variables give
\(\|\nabla V\|_{L^p(W)}\lesssim_{\Omega,p,s}[f]_{B^s_{p,p}(\Gamma)}\).
The set \(L^{-1}(\phi(\{|z|=1/2\}))\) is compact in \(\D\).
The Poisson kernel there is bounded, so
\(\sup_{|z|=1/2}|V(z)|\lesssim_\Omega\|f\|_{L^p(\Gamma)}\).
Integrating \(V\) along radii from \(1/2\) to the circle and applying
H\"older's inequality gives
\[
 \|f\circ\phi\|_{L^1(\T)}
 \lesssim_\Omega \|f\|_{L^p(\Gamma)}
   +\|\nabla V\|_{L^p(W)}
       \left(\int_\D W^{-1/(p-1)}\,dA\right)^{1/p'} .
\]
The last integral is finite by the \(B_p\) test on the whole disk.
Thus Lipschitz approximants \(f_j\to f\) in the Besov norm are
Cauchy in \(L^1\) of harmonic measure. Their limit there is \(f\),
by absolute continuity with respect to arclength. The disk Poisson
formula now gives local uniform convergence of \(H_\Omega f_j\) to
\(H_\Omega f\). By \eqref{eq:quotient} and \eqref{eq:AD} their
gradients are Cauchy in \(L^p(\Omega,\delta^\alpha dA)\). Local
uniform convergence of harmonic functions identifies the limit with
\(\nabla H_\Omega f\).
The trace is \(f\) by the preceding identification and uniqueness of
the \(L^1(\T)\) boundary values of the Poisson extension.

\section{The unweighted estimate on bounded domains}\label{sec:brennan}

Recall the class \(\calS_b\) in \eqref{eq:bounded-spectrum}.
Each \(\psi\in\calS_b\) has bounded image, and the bound on its image
may depend on \(\psi\). For \(1<q<\infty\) write
\[
 M_q=\sup_{\psi\in\calS_b}\int_\D|\psi'(z)|^{2-q}\,dA(z).
\]
For \(g=\psi^{-1}\), the integral equals
\(\int_{\psi(\D)}|g'(w)|^q\,dA(w)\). In this section we ask when there
is a single bound for all the normalized maps. The corresponding question
for each fixed bounded domain is discussed in Proposition~\ref{prop:single}.

\begin{theo}\label{thm:brennan}
Let \(1<p<\infty\). The following conditions are equivalent.
\begin{enumerate}[label=\textup{(\roman*)}]
\item \(M_p<\infty\) and \(M_{p'}<\infty\).
\item \(\Berg_\Omega\) extends boundedly on \(L^p(\Omega)\) for every
bounded simply connected plane domain \(\Omega\), with norm bounded by
a constant depending only on \(p\).
\item For \(s=1-1/p\), estimate \eqref{eq:AD} holds on every bounded
Jordan domain, with a constant depending only on \(p\).
\end{enumerate}
These conditions hold precisely for \(4/3<p<4\). For \(p=2\), the best
constant in each of the two operator estimates is equal to one.
\end{theo}

\begin{proof}
Suppose \textup{(i)} holds, and let \(\phi:\D\to\Omega\) be a Riemann
map. For \(\sigma\in\Aut(\D)\) let \(g=\phi\circ\sigma\).
The map \((g-g(0))/g'(0)\) belongs to \(\calS_b\). The box estimate in
Theorem~\ref{thm:orbit} with \(\alpha=0\) therefore gives
\[
 [|\phi'|^{2-p}]_{B_p}\lesssim_p M_p M_{p'}^{p-1}.
\]
The quantitative B\'ekoll\'e--Bonami estimate yields \textup{(ii)}.
Lemma~\ref{lem:disk} and conformal transfer then give \textup{(iii)}.

Assume \textup{(iii)}. In the converse part of Theorem~\ref{thm:weighted}
we may take \(\widetilde\omega=1\); hence the constants in the Cauchy
potential estimate depend only on \(p\). We obtain a uniform Bergman
bound on bounded Jordan domains. Now fix \(\psi\in\calS_b\) and consider
\(\psi_r(z)=\psi(rz)/r\) for \(0<r<1\). Its image is a bounded Jordan
domain with analytic boundary. Applying the indicator test in
Theorem~\ref{thm:orbit} to \(\psi_r\) and its dual exponent gives bounds
for both integrals, independently of \(\psi\) and \(r\).
Fatou's lemma as \(r\uparrow1\) gives \textup{(i)}.

If \(4/3<q<4\), then \(-2<2-q<2/3\). The majorant in
Lemma~\ref{lem:means} is strictly less than \(1\) on this interval,
so integration in the radial variable gives \(M_q<\infty\).
Conjugation \(q\mapsto q'\) leaves \((4/3,4)\) invariant.

To see sharpness using bounded domains alone, for \(0<r<1\) take
\[
 k_r(z)=\frac{z}{(1-rz)^2},\qquad k_r'(z)=\frac{1+rz}{(1-rz)^3}.
\]
These normalized dilates of the Koebe map have bounded analytic Jordan
images. Put \(e=2-q\). Take a fixed interior sector at \(1\), and let
\(\rho=|1-z|\) range from \(2(1-r)\) to a small fixed \(c>0\). There
\(|k_r'(z)|\asymp\rho^{-3}\) uniformly as \(r\uparrow1\). On the
corresponding sector at \(-1\), with \(\rho=|1+z|\), one has
\(|k_r'(z)|\asymp\rho\). The two sectors thus contribute lower bounds
comparable, respectively, to
\[
 \int_{2(1-r)}^c\rho^{1-3e}\,d\rho,\qquad
 \int_{2(1-r)}^c\rho^{1+e}\,d\rho.
\]
The first tends to infinity when \(q\le4/3\), the second when \(q\ge4\),
with logarithmic divergence at either endpoint. Finally, at \(p=2\)
orthogonal projection is contractive and harmonic extension minimizes
Dirichlet energy. Taking a nonzero holomorphic function for the first
estimate and a nonconstant harmonic competitor on the disk for the
second shows that both optimal constants are one.
\end{proof}
\section{The range of the trace estimate on bounded interiors}\label{sec:regions}
\subsection{Radial-Lipschitz curves}
Let \(\mathcal R_{\rm ca}\) denote the set of pairs \((x,s)\in(0,1)^2\)
for which \eqref{eq:AD} holds on each bounded chord-arc domain. The
constant is allowed to depend on the curve. We define \(\mathcal R_{\rm rad}\)
in the same way for radial-Lipschitz curves. Recall that such a curve
has a parametrization \(z_0+\rho(\theta)e^{i\theta}\), where \(\rho\)
is positive, Lipschitz and \(2\pi\)-periodic. Each radial-Lipschitz
curve is chord-arc, and consequently
\(\mathcal R_{\rm ca}\subseteq\mathcal R_{\rm rad}\).

\begin{figure}[htbp]
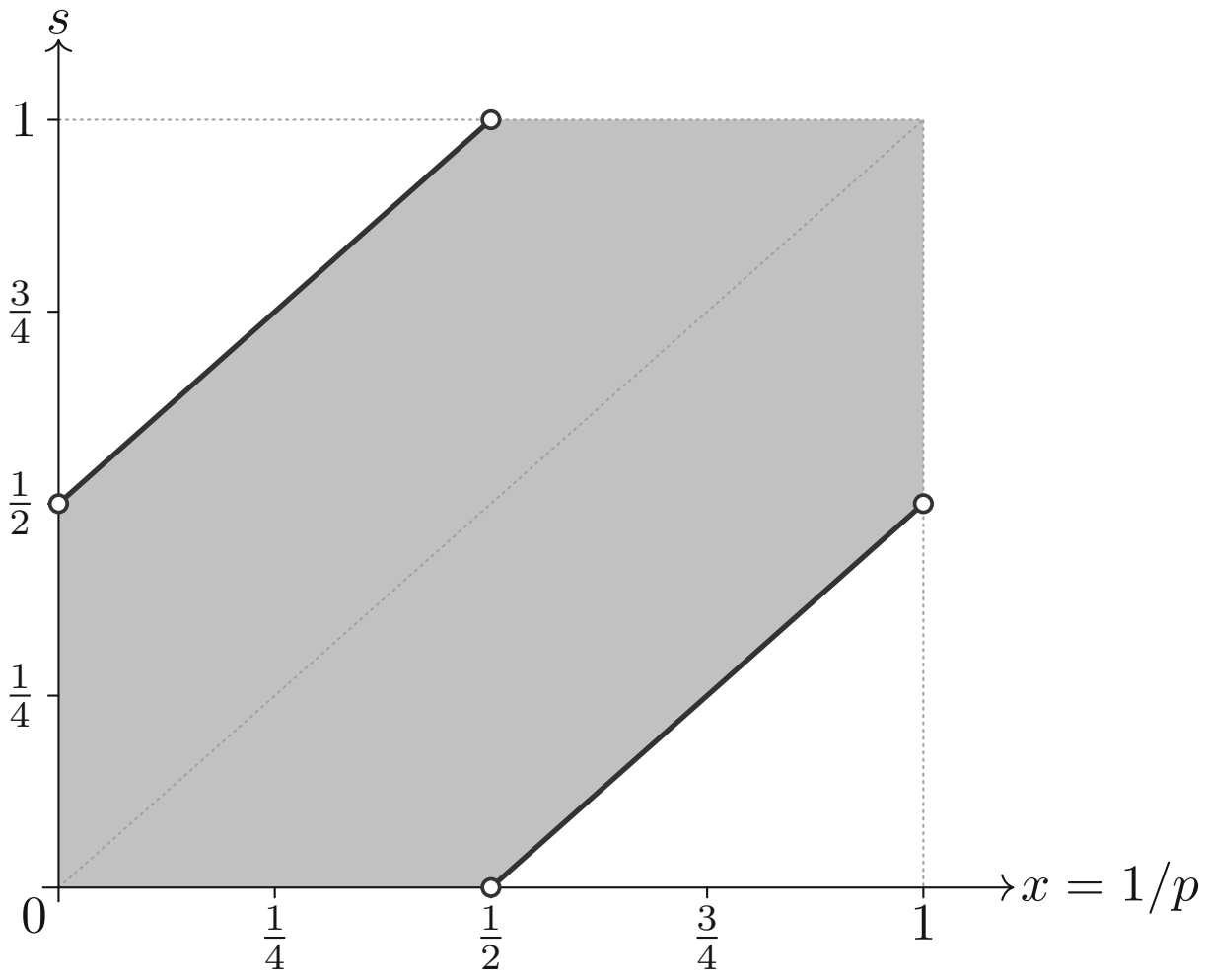

\centering\RadialFigure
\caption{Range for radial-Lipschitz interiors. The two solid sloping
edges are included for \(0<x,s<1\). The dotted diagonal is \(s=1/p\).}
\label{fig:radial}
\end{figure}

For radial-Lipschitz interiors we proved in
\cite[Corollary~1.5 and Theorem~1.6]{WZ} that
\[
 \mathcal R_{\rm rad}=\{(x,s)\in(0,1)^2:\ |s-x|\le\tfrac12\}.
\]
Figure~\ref{fig:radial} shows this range. On the boundary circle
the derivative modulus of the interior Riemann
map belongs to \(A_2(\T)\). This property is used in the proof of the
positive result. A reentrant corner gives the failure on each side of
the strip. For general chord-arc curves the \(A_2\) condition can fail
\cite{JZ}. To obtain positive results for this larger class we use the
area weights of Theorem~\ref{thm:weighted}.

\subsection{An application of interpolation}
Fix a bounded chord-arc domain \(\Omega\). If the Bergman projection
is bounded at \((x_0,s_0)\) and \((x_1,s_1)\), the Stein--Weiss
interpolation theorem \cite{SW} applies with weights \(\delta^{\alpha_0}\)
and \(\delta^{\alpha_1}\). Indeed, for \(0<\theta<1\),
\[
 x_\theta=(1-\theta)x_0+\theta x_1,\qquad
 \frac{\alpha_\theta}{p_\theta}
 =(1-\theta)\frac{\alpha_0}{p_0}
       +\theta\frac{\alpha_1}{p_1}=1-s_\theta-x_\theta,
 \qquad s_\theta=(1-\theta)s_0+\theta s_1 .
\]
Hence the range for \(\Omega\) is convex in these coordinates. By
Theorem~\ref{thm:weighted}, it is also invariant under
\((x,s)\mapsto(1-x,1-s)\). Both properties pass to the intersection
\(\mathcal R_{\rm ca}\).

\begin{figure}[htbp]
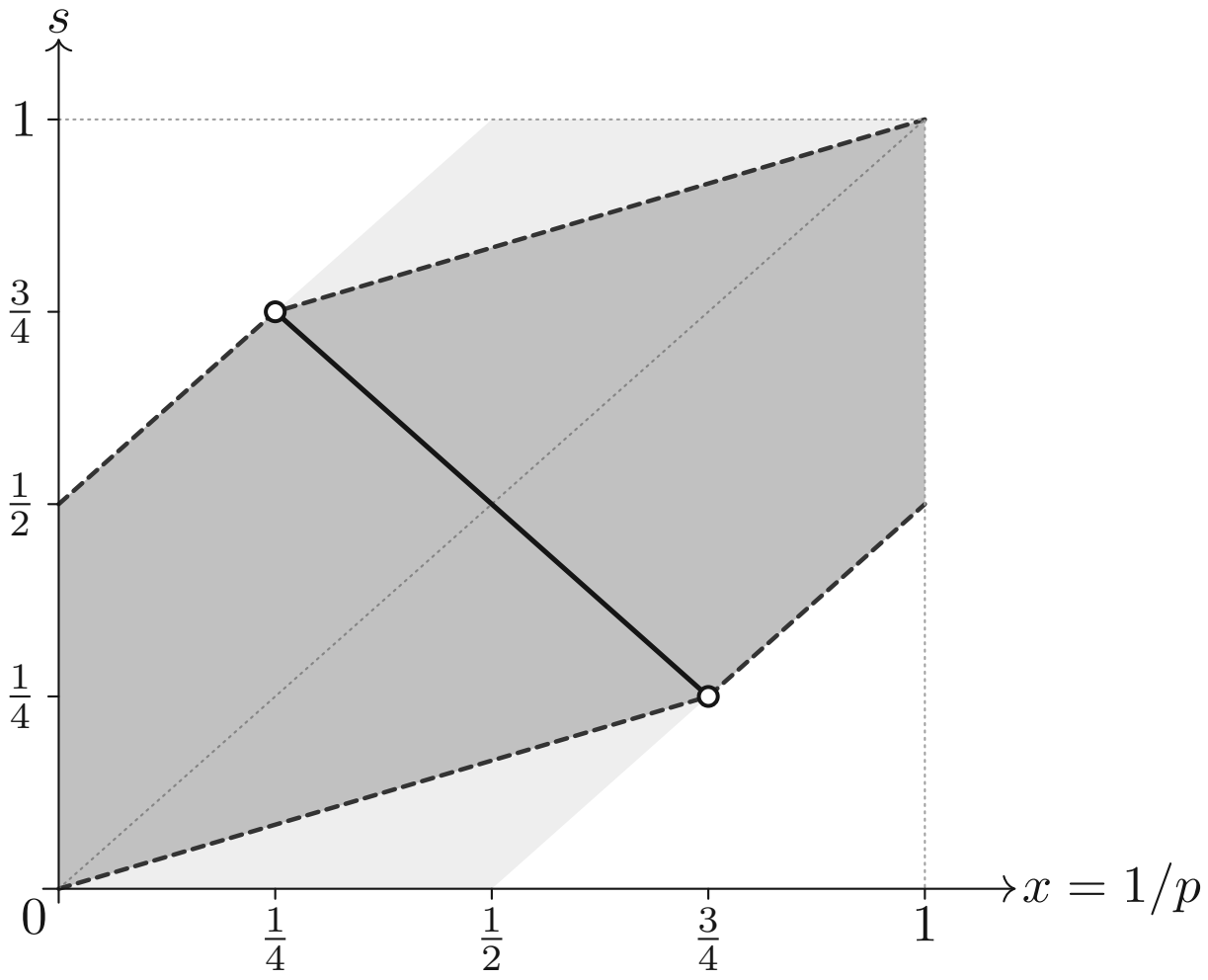

\centering\PolygonFigure
\caption{The interior of the darker polygon is given by \eqref{eq:poly}.
The dark segment is the unweighted range \(4/3<p<4\) with a constant
independent of the domain. The lighter part belongs to the radial-Lipschitz strip.}
\label{fig:poly}
\end{figure}

On the diagonal \(s=x\), both powers of the conformal derivative in
\eqref{eq:orbit} vanish. On the line \(s=1-x\), Theorem~\ref{thm:brennan}
gives the open segment \(1/4<x<3/4\). Finally, on any bounded chord-arc
interior we have the trace identity for \(x\le s<(1+x)/2\) by
\cite[Theorem~1.7]{WZ}. Taking convex combinations of these points and
their reflections gives
\begin{equation}\label{eq:poly}
 1-U_0(1-x)<s<U_0(x),\qquad
 U_0(x)=\min\{x+\tfrac12,(2+x)/3\}.
\end{equation}
The upper vertices of the closed polygon in Figure~\ref{fig:poly} are
\((0,1/2),(1/4,3/4),(1,1)\). Each can be approached by admissible
points, so that its interior is obtained by interpolation at finite
exponents.

\subsection{Integral means under a change of base point}
Let \(\phi:\D\to\Omega\) map onto a bounded simply connected domain.
For each \(\sigma\in\Aut(\D)\), the normalized map
\[
 f_\sigma(z)=
 \frac{\phi(\sigma(z))-\phi(\sigma(0))}{(\phi\circ\sigma)'(0)}
\]
belongs to \(\mathcal S_b\). The bound \eqref{eq:quadratic} controls
the exponent of each \(f_\sigma\) in \eqref{eq:bounded-spectrum}.
To apply \eqref{eq:orbit}, we need integral estimates whose constants
are independent of \(\sigma\). We shall use the following majorant,
in which \(e\) stands for either \(t\) or \(t_*\):
\begin{equation}\label{eq:majorant}
 b(e)=
 \begin{cases}
 -e-1,&e\le-2,\\
 e^2/4,&-2\le e\le0,\\
 e/2,&0\le e\le2/5,\\
 3e-1,&e\ge2/5 .
 \end{cases}
\end{equation}

\begin{lemma}\label{lem:means}
For \(e\in\mathbb R\) and \(\varepsilon>0\), there is a constant
\(C(e,\varepsilon)\) such that
\begin{equation}\label{eq:radial-bound}
 I_e(r;f)\le C(e,\varepsilon)(1-r)^{-b(e)-\varepsilon},
 \qquad 0<r<1,\quad f\in\mathcal S_b.
\end{equation}
Consequently, if \(\beta+1>b(e)\), then
\(\sup_{f\in\mathcal S_b}\mathcal M(e,\beta;f)<\infty\).
\end{lemma}

\begin{proof}
We first consider \(e\le-2\). Brennan's theorem gives
\(B(-2)=1\) \cite{OA,BIPS}. By Bertilsson's equivalence
\cite[Theorem~3.7, (a) and (f)]{Bertilsson}, applied at \(p=2\),
there is an absolute constant \(C\) such that
\[
 I_{-2}(r;f)\le \frac{C}{1-r},
 \qquad f\in\mathcal S,\quad 0<r<1 .
\]
For \(e<-2\), Koebe's distortion theorem gives
\(|f'(re^{i\theta})|\ge (1-r)/(1+r)^3\ge (1-r)/8\).
Since \(e+2<0\), it follows that
\[
 I_e(r;f)\le \left(\frac{1-r}{8}\right)^{e+2}I_{-2}(r;f)
 \le C_e(1-r)^{e+1}.
\]
Thus \eqref{eq:radial-bound} holds with \(\varepsilon=0\) for \(e\le-2\).

We next consider \(-2<e<0\). To obtain a constant independent of
\(\|f\|_\infty\), we apply the signed-area formula of
\cite[Proposition~2.4]{BIPS} with target weight identically one.
Put \(q=2-e>2\), fix \(k>q/4\), and let \(\lambda=(k-1)q\).
For \(0<\rho<1\), put \(g(z)=f(\rho z)/\rho\), \(s_0=1-|z|^2\), and
\[
 G=g+\frac{s_0g'}{2k\bar z},\qquad
 T=\frac{|z|s_0^{k-1}}{|g'|},\qquad J=\det DG .
\]
Near \(0\), \(T^q|J|=O(|z|^{q-4})\), which is integrable because
\(q>2\). Near \(\partial\D\), \(g\) extends conformally across the
circle, so \(T^q|J|=O_g(s_0^\lambda)\). This is integrable since
\[
 \lambda+1=e^2/4+q(k-q/4)>0 .
\]
The signed-area formula therefore gives \(\int_\D T^qJ\,dA\le0\).
Fix \(1/2<R<1\) with \(4R^2>q/k\). The distortion theorem bounds
\(g'\), \(1/g'\) and \(g''\) on \(|z|\le R\), independently of
\(f,\rho\). The integral of \(T^q|J|\) on this disk is consequently
bounded by \(C(e,k,R)\), and so is the signed integral of \(T^qJ\)
on \(R<|z|<1\) from above.

Write \(M(r)=I_e(r;g)\). The integration-by-parts identity following
(2.13) in \cite[proof of Proposition~2.5]{BIPS} now gives
\[
 \int_R^1 r^{1-e}(1-r^2)^\lambda
           (4r^2-q/k)M(r)\,dr \le C(e,k,R).
\]
Indeed, the boundary term at \(1\) vanishes because \(\lambda>-1\);
the other boundary term involves only \(M(R)\) and \(M'(R)\), which
are bounded by distortion. The mean \(M\) is nondecreasing by
subharmonicity. Integrating over \([r,(1+r)/2]\) thus gives
\(M(r)\le C(e,k,R)(1-r)^{-\lambda-1}\) for \(R\le r<1\).
Letting \(\rho\uparrow1\) and taking \(k\) sufficiently close to
\(q/4\) proves \eqref{eq:radial-bound}. Distortion handles \(r<R\).

For \(e=0\) the circular mean is \(2\pi\).
For \(e>2/5\), Feng and MacGregor \cite{FM} give the uniform bound
\(I_e(r;f)\le C(e)(1-r)^{-(3e-1)}\).
For \(0<e\le2/5\), H\"older's inequality between \(0\) and \(d>2/5\)
gives the exponent \(e(3d-1)/d\), which tends to \(e/2\) as
\(d\downarrow2/5\). Finally, take
\(0<\varepsilon<\beta+1-b(e)\) in \eqref{eq:radial-bound} and
integrate against \(r(1-r)^\beta\,dr\).
\end{proof}

\begin{lemma}\label{lem:fixed}
Let \(\phi:\D\to\Omega\) be a Riemann map onto a bounded quasidisk.
If \(\beta>-1\) and \(b(e)\le\beta+1\), then
\[
 \sup_{\sigma\in\Aut(\D)}
    \mathcal M(e,\beta;\phi\circ\sigma)<\infty .
\]
The constant may depend on \(\Omega\).
\end{lemma}

\begin{proof}
The case \(e=0\) follows by integration in polar coordinates. Suppose
\(e\ne0\) and put \(g=\phi\circ\sigma\). Write
\(N_g=g''/g'\) and \(S_g=N_g'-N_g^2/2\). Since \(\Omega\) is a
quasidisk, \(S_\phi\) lies in the open set of Schwarzians of
conformal maps with quasiconformal extensions to the sphere. Here the
norm is \(\|S\|_*=\sup_{z\in\D}(1-|z|^2)^2|S(z)|\) \cite[\S19]{Bers}.
Pullback by \(\sigma\) preserves this open set and is an isometry.
Thus a ball of the same positive radius about each
\(S_g=(S_\phi\circ\sigma)(\sigma')^2\) lies in the open set.

For \(0<a<1\), take the primitive \(H\) with \(H(0)=0\) and
\(H'=(g'/g'(0))^{1/a}\), using the branch with \(H'(0)=1\). We have
\[
 S_H-S_g=(a^{-1}-1)S_g
        +\tfrac12(a^{-1}-a^{-2})N_g^2 .
\]
The distortion estimates \(\|S_g\|_*\le6\) and
\(\sup_{\D}(1-|z|^2)|N_g(z)|\le6\) allow us to choose \(a<1\)
sufficiently close to \(1\), independently of \(\sigma\), so that
\(S_H\) belongs to the ball about \(S_g\). Hence \(H\) differs from
a univalent meromorphic map by a M\"obius transformation. It follows
that \(H\) is univalent. For \(0<\rho<1\), its dilation
\(H_\rho(z)=H(\rho z)/\rho\) belongs to \(\mathcal S_b\).
Since \(b(ae)<b(e)\le\beta+1\), Lemma~\ref{lem:means} gives a bound
for \(\mathcal M(ae,\beta;H_\rho)\) independent of \(\rho,\sigma\).
Let \(\rho\uparrow1\) and apply Fatou's lemma. The identity
\(|H'|^{ae}=|g'/g'(0)|^e\) gives the desired result.
\end{proof}

\subsection{A sufficient range from integral means}
We determine where Lemmas~\ref{lem:means} and~\ref{lem:fixed} bound
both moments in \eqref{eq:orbit}. Write \(x=1/p\) and set
\begin{equation}\label{eq:band}
 U(x)=
 \begin{cases}
 x+\tfrac12,&0<x\le\tfrac14,\\
 2\sqrt{x}-x,&\tfrac14<x<1,
 \end{cases}
 \qquad L(x)=1-U(1-x).
\end{equation}
\begin{theo}\label{thm:band}
If \(L(x)<s<U(x)\), then \eqref{eq:AD} holds on every bounded Jordan
domain with a constant depending only on \(p,s\). If
\(L(x)\le s\le U(x)\), then \eqref{eq:AD} holds on each bounded
quasidisk with a constant which may also depend on \(\Omega\).
Consequently, on each bounded chord-arc domain the trace identity in
Main Theorem~\ref{main:interior} holds throughout the closed band
inside the open unit square.
\end{theo}
\begin{proof}
For a constant independent of \(\Omega\), Lemma~\ref{lem:means} applies to
the two moments of Theorem~\ref{thm:orbit} provided that
\[
 b(t)<1+\alpha,\qquad b(t_*)<1+\alpha_*.
\]
Indeed, the box calculation in Theorem~\ref{thm:orbit} bounds
\([W]_{B_p}\) by a constant depending on \(p,s\) times the first
moment supremum in \eqref{eq:orbit} times the \((p-1)\)-st power of
the second. The disk projection estimate and Theorem~\ref{thm:weighted}
then give \eqref{eq:AD} with a constant depending only on \(p,s\).
On a fixed bounded quasidisk Lemma~\ref{lem:fixed} permits equality in
either test, with a bound that may depend on the domain.

First suppose \(s\ge x\) and write
\[
 u=\frac{s-x}{x},\qquad v=\frac{s-x}{1-x}.
\]
Then \(t=-u,\ t_*=v,\ 1+\alpha=(1-s)/x\), and
\(1+\alpha_*=s/(1-x)\). By \eqref{eq:majorant},
\(b(v)=\max\{v/2,3v-1\}\). The inequality
\(v/2<s/(1-x)\) holds since \(s+x>0\). The other inequality,
\(3v-1<s/(1-x)\), reduces to \(s<x+1/2\).
For \(s\le3x\) we have \(0\le u\le2\), so the first moment test reads
\[
 \frac{(s-x)^2}{4x^2}<\frac{1-s}{x}
 \quad\Longleftrightarrow\quad (s+x)^2<4x.
\]
Thus \(s<2\sqrt{x}-x\) in this case. For \(s\ge3x\) we have
\(u\ge2\), and \(b(-u)=u-1<(1-s)/x\) gives \(s<x+1/2\).

If \(x<1/4\), then \(3x<2\sqrt{x}-x\) and \(3x<x+1/2\).
Both tests therefore hold up to \(s=3x\), and above that line both
require \(s<x+1/2\). If \(x>1/4\), then \(x+1/2<3x\), so no
\(s\ge3x\) passes both tests. Below \(3x\) the effective bound is
\(s<2\sqrt{x}-x\), since
\[
 (x+1/2)-(2\sqrt{x}-x)=2(\sqrt{x}-1/2)^2\ge0 .
\]
At \(x=1/4\) the three expressions agree at \(3/4\). This proves the
upper bound in \eqref{eq:band}. Under \((x,s)\mapsto(1-x,1-s)\) the
two moment tests exchange places. Hence on \(s\le x\) the condition
is \(1-s<U(1-x)\), or \(s>L(x)\). Replacing the strict inequalities
by weak ones gives both edges for each fixed quasidisk. For a chord-arc
interior, \eqref{eq:quotient} and the trace identification in
Section~\ref{sec:harmonic} now give the trace identity in Main
Theorem~\ref{main:interior}.
\end{proof}

\begin{figure}[htbp]
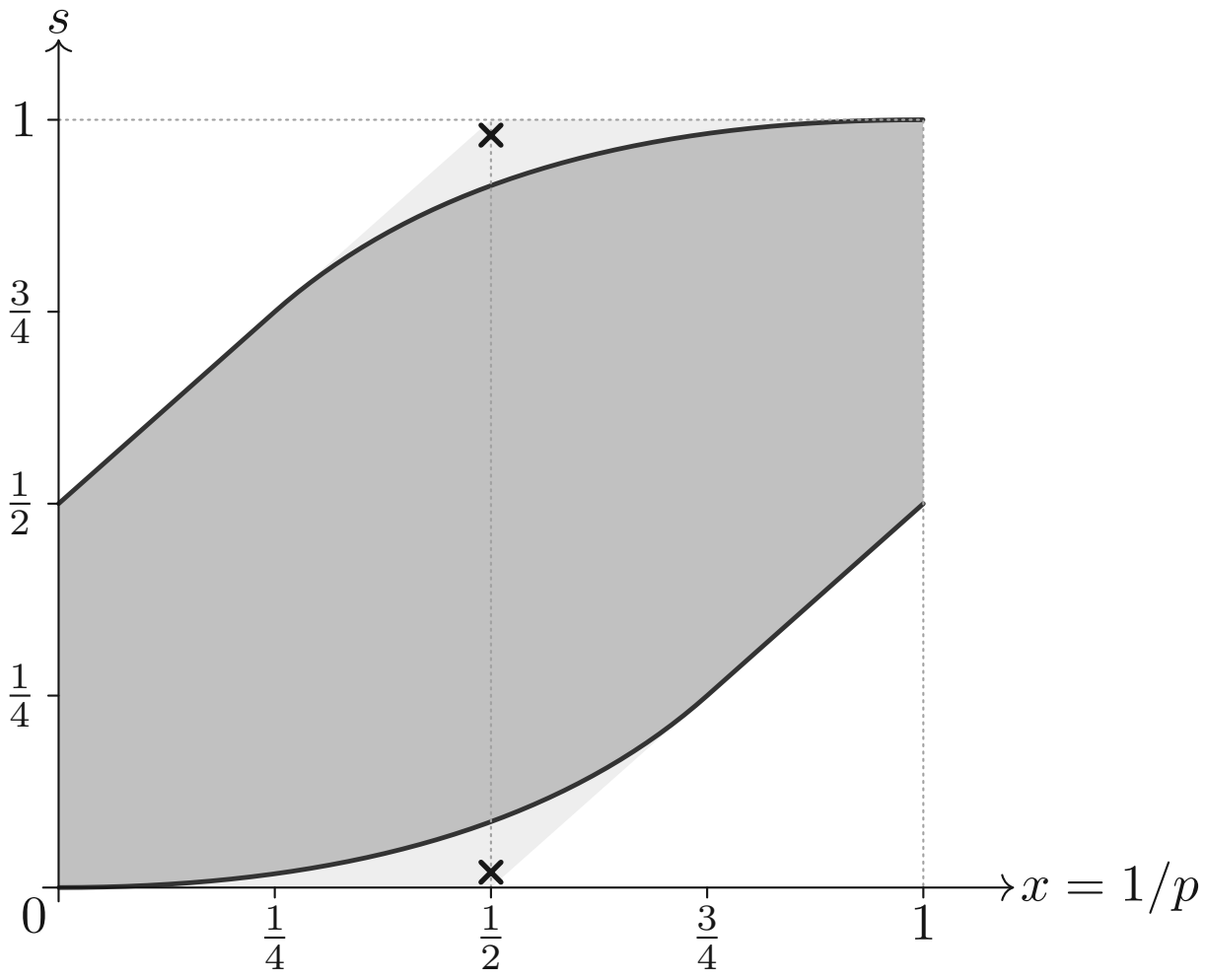

\centering\SpectrumFigure
\caption{The darker region is the sufficient band \eqref{eq:band}.
Its edges are included on each bounded chord-arc domain. The crosses
mark failure on the domain of Theorem~\ref{thm:strict}. The lighter
shading shows the remainder of the radial-Lipschitz strip.}
\label{fig:band}
\end{figure}

On the vertical line \(p=2\) in Figure~\ref{fig:band},
Theorem~\ref{thm:band} gives
\[
 \tfrac32-\sqrt2\le s\le\sqrt2-\tfrac12 .
\]
On the unweighted line \(s=1-1/p\) it gives \(4/3\le p\le4\) for each
bounded quasidisk. The endpoint constants can depend on the quasidisk,
as is also seen from the family of bounded Jordan domains used in the
proof of Theorem~\ref{thm:brennan}.
\FloatBarrier
\section{Failure of the trace estimate on a bounded chord-arc domain}\label{sec:strict}

On the line \(p=2\), Section~\ref{sec:regions} gives the upper trace
estimate on every bounded chord-arc interior for
\(\tfrac32-\sqrt2\le s\le\sqrt2-\tfrac12\). On a bounded radial-Lipschitz
domain it holds for every \(0<s<1\) \cite{WZ}. We now construct one
chord-arc domain on which it fails at two values of \(s\).

\begin{theo}\label{thm:strict}
There is a bounded chord-arc domain \(\Omega\) on which the almost-Dirichlet
estimate \eqref{eq:AD} fails for both \((p,s)=(2,49/50)\) and
\((p,s)=(2,1/50)\). For \(s=49/50\) there is a function
\(G\in C_c^\infty(\C)\) of finite weighted energy on \(\Omega\) whose
boundary values have a harmonic extension of infinite weighted energy.
\end{theo}

We work first at \(s=49/50\), where the weight in the energy is
\(\delta^{-v}\), \(v=24/25\). The idea is to make a conformal map
compress many boundary intervals at the same time. An interval \(J\)
of angular length \(h\) will give a boundary arc of diameter \(R_J\)
much smaller than \(h\). We choose boundary values that vanish on
these arcs at all sufficiently fine scales. Harnack's inequality forces their harmonic
extension to be at least \(ch\) on a nearby disk of radius comparable
to \(R_J\). This change in value costs at least \(ch^2/R_J^v\) in
weighted energy. The construction supplies enough such intervals for
their total cost at a single generation to tend to infinity.

\subsection{A conformal map that compresses selected intervals}

Write \(b=100\) and \(e(t)=\exp(2\pi it)\) for \(t\in\R/\mathbb Z\).
Define \(f(0)=0\) and
\[
 f'(z)=\exp\!\left(\sum_{j=0}^{\infty}z^{b^j}\right),\qquad z\in\D .
\]
At \(z=re(t)\), the logarithm of \(|f'(z)|\) is a sum of cosines
with coefficients \(r^{b^j}\). Thus a negative sum over the first
few scales makes the image small. We first check that \(f\) is
univalent and that we may also use it to deform the circle from outside.

\paragraph{Extension across the circle.}
We use Becker's quasiconformal extension criterion \cite{Becker}.
Since \(f'\) never vanishes, it suffices to check that
\(\sup_{w\in\D}(1-|w|^2)|wf''(w)/f'(w)|<1\). The extension equals
\(f\) on \(\D\) and is given outside the circle by
\[
 \Phi(z)=f(w)+(z-w)f'(w),\qquad w=1/\bar z,\quad |z|>1 .
\]
Here \(\Phi_z=f'(w)\) and
\(|\Phi_{\bar z}/\Phi_z|=(1-|w|^2)|wf''(w)/f'(w)|\).
To bound this ratio, put \(u=-\log|w|\) and \(y_j=ub^j\).
Since \(1-e^{-2u}\le2u\), the ratio is at most
\[
 2\sum_{j\ge0}y_je^{-y_j}
 \le 2\left(\frac{\sqrt b}{b-1}+\frac1{\mathrm e}
                +\frac{e^{-5}}{1-e^{-5}}\right)<0.96 .
\]
Indeed, the \(y_j<1/10\) have sum at most \(\sqrt b/(b-1)\), at most
one \(y_j\) lies in \([1/10,10)\), and \(y e^{-y}\le e^{-y/2}\)
for \(y\ge10\).

Thus \(\Phi\) is a quasiconformal homeomorphism of the plane.
In particular, it is quasisymmetric and \(f(\D)\) is bounded.

\paragraph{Two requirements on the intervals.}
We shall repeatedly subdivide an interval into \(b^N\) equal parts
and keep the same \(M\) parts each time. A word of \(N\) base-\(b\)
digits specifies one such part. The following observation gives both
the contraction we need and enough intervals to force divergence.

\begin{lemma}\label{lem:cx-digits}
For arbitrarily large \(N\) there are \(M\) words starting with digit
\(b/2\) and a number \(0<\eta<1\) such that
\[
 \sum_{j=0}^{N-1}\cos(2\pi b^jt)\le\log\eta
 \qquad\text{on every selected word interval}.
\]
Writing \(\ell=b^{-N}\) for the length of a word interval, we have
\begin{equation}\label{eq:cx-gap}
 Q=M\ell^{\,2-v}\eta^{-v}>1 .
\end{equation}
The number \(\eta\) can be made arbitrarily small.
\end{lemma}

The first inequality makes the map contract on each selected block.
The factor \(Q\) measures how the energy lower bound grows when we
pass from one generation to the next. We give the finite count proving
the lemma in Section~\ref{sec:cx-digits}.

\paragraph{Repeating the block.}
Start with the base-\(b\) interval \(J_0=[0,1/b]\) in
\(\R/\mathbb Z\), of length \(h_0=1/b\). In each
retained interval keep the \(M\) children specified by the selected
words. Let \(E\) be the intersection of the successive unions of
closed intervals. At generation \(n\) there are \(M^n\) intervals,
each of length \(h_n=h_0\ell^n\). Since the first digit of every
block is \(b/2\), \(E\cap J\) lies in the middle half of each
retained \(J\).

For an interval \(J\) of this generation let \(t_J\) be its midpoint
and set \(z_J=(1-h_n)e(t_J)\) and \(R_J=h_n|f'(z_J)|\).
If \(h_n=b^{-k}\), then, uniformly for \(t\in J\),
\[
 \log|f'(z_J)|=\sum_{j=0}^{k-1}\cos(2\pi b^jt)+O(1).
\]
Indeed, removing the radial factors and replacing \(t_J\) by \(t\)
in the first \(k\) terms costs at most \(C h_n\sum_{j<k}b^j\).
The remaining terms have absolute sum at most
\(\sum_{i\ge0}e^{-b^i}\). Both bounds are independent of \(N\).
To apply Lemma~\ref{lem:cx-digits} on a parent interval
\(J=[m/b^k,(m+1)/b^k]\), write \(u=b^kt-m\). For \(0\le j<N\),
\[
 \cos(2\pi b^{k+j}t)=\cos(2\pi b^j u),
\]
since \(b^jm\) is an integer. On a retained child, \(u\) runs over a
selected word interval, so the next \(N\) terms have sum at most
\(\log\eta\). At generation \(n\), we have \(k=1+nN\), and the sum
for \(\log|f'(z_J)|\) consists of \(n\) such blocks and the initial
term \(\cos(2\pi t)\), whose absolute value is at most one. This gives
the first inequality below.
For the second, compare a child \(J'\) and its parent at the same
\(t\in J'\). The terms coming from the parent cancel and one block remains.
\[
 R_J\le C h_n\eta^n,\qquad R_{J'}\le C\ell\eta R_J .
\]
Fix \(N\) large enough that \(C\eta\le1/2\). Since \(M\ell\le1\),
we have obtained the length estimate
\begin{equation}\label{eq:cx-children}
 \sum_{J'\ {\rm child\ of}\ J} R_{J'}\le \tfrac12 R_J .
\end{equation}

\subsection{Constructing the chord-arc boundary}

Keep the unit circle over \(E\) and push it outward over every gap.
More precisely, let \(d_E(t)\) denote distance to \(E\) in
\(\R/\mathbb Z\), and put
\[
 \gamma(t)=(1+d_E(t))e(t),\qquad
 \Xi(t)=\Phi(\gamma(t)),\qquad \Gamma=\Xi(\R/\mathbb Z).
\]
The function \(d_E\) is Lipschitz, and radial projection recovers
\(e(t)\) from \(\gamma(t)\). Thus \(\gamma\) is bi-Lipschitz and
\(\Xi\) is quasisymmetric. The bounded interior \(\Omega\) of
\(\Gamma\) contains \(f(\D)\), and \(\Xi(t)=\Phi(e(t))\) on \(E\).
It remains to control the length of each arc by its endpoint chord.

\paragraph{Comparing diameter and speed.}
Let \(I\) have length \(h\le1/2\), midpoint \(t_I\), and image diameter
\(A_I=\operatorname{diam}\Xi(I)\). Move a distance \(h\) radially out
from \(\gamma(t_I)\) to \(y=(1+d_E(t_I)+h)e(t_I)\), and put
\(S_I=|f'(1/\bar y)|\). We claim that
\[
 A_I\asymp hS_I,\qquad
 |\Xi'(t)|\lesssim_c S_I\quad\text{for a.e. }t\in I
                              \text{ with }d_E(t)\ge ch .
\]
Indeed, the disk \(B(y,h/4)\) is outside the unit circle. Its
reflected points are at distance comparable to \(h+d_E(t_I)\) from
the circle and at bounded hyperbolic distance from \(1/\bar y\).
Koebe distortion makes \(|f'|\asymp S_I\) on these reflected points.
Since \(\Phi_z(z)=f'(1/\bar z)\) and \(|\Phi_{\bar z}|\le0.96|\Phi_z|\),
the derivative of \(\Phi\) on the disk is bounded by \(CS_I\) and
its Jacobian is bounded below by \(cS_I^2\). Its image consequently
has diameter at most \(ChS_I\) and area at least \(ch^2S_I^2\).
Quasisymmetry compares its diameter with \(A_I\), since the disk
and \(\gamma(I)\) have comparable diameters and are \(O(h)\) apart.
For the speed bound, \(d_E(t)\ge ch\) ensures that
\(1/\overline{\gamma(t)}\) is also at bounded hyperbolic distance from
\(1/\bar y\). Apply the same derivative bound along the Lipschitz
curve \(\gamma\).

\paragraph{Summing lengths.}
On a retained interval \(J\), \(d_E(t_J)\le |J|\), so the reflected
point \(1/\bar y\) is at bounded hyperbolic distance from \(z_J\).
Thus \(A_J\asymp R_J\). Outside its children, \(J\) has
\(d_E(t)\ge\ell |J|/4\), because \(E\) lies in the middle half of
every child. This part of \(\Xi(J)\) therefore has length at most
\(C_N R_J\). At depth \(m\) below \(J\), the total of the descendant
scales is at most \(2^{-m}R_J\) by \eqref{eq:cx-children}.
Their image arcs cover \(\Xi(E\cap J)\), so this set has zero
one-dimensional Hausdorff measure. On every gap the parametrization
is locally Lipschitz. Summing the lengths of the gaps yields
\[
 \operatorname{length}\Xi(J)\le C_N R_J\sum_{m\ge0}2^{-m}
 \lesssim_N R_J .
\]

For any interval \(I\) of length \(h<h_0\),
choose a generation with interval length \(H\) satisfying
\(h\le H<h/\ell\). At most three retained intervals \(J\) of this
generation meet \(I\). For each of them, quasisymmetry gives
\(R_J\lesssim_N A_I\), since \(H/h\le1/\ell\).
On the rest of \(I\) we have \(d_E\ge H/4\), so the derivative
estimate above bounds its image length by \(C A_I\).
Consequently \(\operatorname{length}\Xi(I)\lesssim_N A_I\).

The whole curve has finite length by the estimate on \(J_0\) and
local Lipschitz continuity away from \(E\). For \(h_0\le |I|\le1/2\)
the endpoint chord is bounded below by compactness. For the smaller
intervals, quasisymmetry bounds \(A_I\) by a constant times the
endpoint chord. Taking the shorter angular interval between any two
parameters proves that \(\Gamma\) is chord-arc.

\subsection{Why the harmonic extension has infinite energy}

\begin{proof}[Proof of Theorem~\ref{thm:strict}]
Choose \(G\in C_c^\infty(\C)\) to be a nonnegative bump centered at a
point of \(\Gamma\setminus\Xi(E)\), positive there and supported away
from \(\Xi(E)\). Its own energy is finite. Indeed, partitioning the
rectifiable curve \(\Gamma\) into arcs of length at most \(r\) shows
that its \(r\)-neighborhood has area \(O_\Gamma(r)\) for \(0<r<1\).
Summing over the layers \(2^{-j-1}<\delta\le2^{-j}\) gives
\(\int_\Omega\delta^{-v}\,dA<\infty\), since \(v<1\).
The gradient of \(G\) is bounded.

Let \(U=H_\Omega(G|_\Gamma)\). Its boundary data are nonnegative
and positive on an arc, so \(U>0\) in \(\Omega\). For each retained
\(J\), choose \(t_J^*\in E\cap J\) and set
\[
 q_J=\Xi(t_J^*)\in\Gamma,\qquad w_J=f(z_J)\in\Omega .
\]
The points \(e(t_J^*)\) and \(z_J\) are at distance comparable to
\(h_n\). Comparing with \(B(z_J,h_n/4)\) by quasisymmetry and using
Koebe's theorem, we get \(|q_J-w_J|\asymp R_J\) and
\(B(w_J,cR_J)\subset f(\D)\). Harnack's inequality on \(\D\) gives
\[
 U(w_J)=(U\circ f)(z_J)\ge\frac{h_n}{2-h_n}U(f(0)).
\]
Another application of Harnack's inequality gives \(U\gtrsim h_n\)
on the concentric disk of half the radius. Fix \(C\) so that this
disk is contained in \(B_J=B(q_J,CR_J)\). At all sufficiently large
generations \(U=G=0\) on \(\Gamma\cap B_J\), since \(R_J\to0\)
uniformly and the support of \(G\) is disjoint from \(\Xi(E)\).
Figure~\ref{fig:counterexample-scales} shows the two scales.

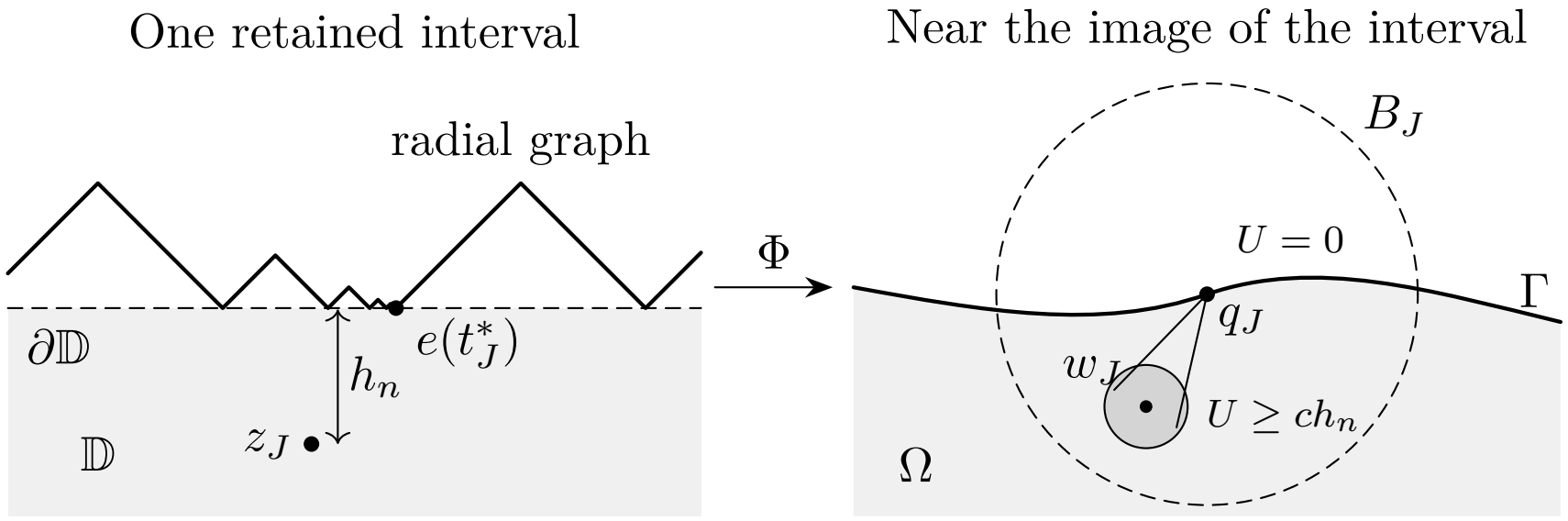
\begin{figure}[htbp]
\centering
\begin{tikzpicture}[x=1cm,y=1cm,font=\small,line cap=round,line join=round]
  \begin{scope}
    \node at (2.5,3.5) {One retained interval};
    \fill[black!6] (0,0) rectangle (5,1.5);
    \draw[densely dashed] (0,1.5) -- (5,1.5);
    \draw[thick] (0,1.75) -- (.65,2.4) -- (1.55,1.5)
      -- (1.93,1.88) -- (2.31,1.5) -- (2.46,1.65)
      -- (2.61,1.5) -- (2.67,1.56) -- (2.73,1.5)
      -- (2.76,1.53) -- (2.79,1.5) -- (2.8,1.5)
      -- (3.7,2.4) -- (4.6,1.5) -- (5,1.9);
    \node[above] at (3.7,2.4) {radial graph};
    \node[below right] at (0,1.48) {\(\partial\mathbb D\)};
    \fill (2.8,1.5) circle (1.6pt);
    \node[anchor=west,inner sep=1pt] at (2.90,1.25) {\(e(t_J^*)\)};
    \fill (2.19,.52) circle (1.6pt);
    \node[left] at (2.19,.52) {\(z_J\)};
    \draw[<->,thin] (2.38,.52) -- node[right,inner sep=2pt] {\(h_n\)} (2.38,1.49);
    \node at (.65,.45) {\(\mathbb D\)};
  \end{scope}
  \draw[-{Stealth[length=2mm]}] (5.1,1.65) -- node[above] {\(\Phi\)} (5.95,1.65);
  \begin{scope}[shift={(6.1,0)}]
    \node at (2.55,3.5) {Near the image of the interval};
    \fill[black!6] (0,0) -- (5.1,0) -- (5.1,1.40)
      .. controls (4.15,1.63) and (3.34,1.87) .. (2.55,1.6)
      .. controls (1.78,1.33) and (.93,1.48) .. (0,1.65) -- cycle;
    \draw[thick] (0,1.65) .. controls (.93,1.48) and (1.78,1.33) .. (2.55,1.6)
      .. controls (3.34,1.87) and (4.15,1.63) .. (5.1,1.40);
    \draw[densely dashed] (2.55,1.60) circle (1.52);
    \node[above right,inner sep=1pt] at (3.63,2.70) {\(B_J\)};
    \draw[fill=black!17] (2.11,.79) circle (.30);
    \draw[thin] (1.88,.91) -- (2.55,1.6) -- (2.33,.64);
    \node[above,inner sep=1pt] at (3.15,1.86) {\scriptsize \(U=0\)};
    \fill (2.11,.79) circle (1.3pt);
    \node[above left,inner sep=2pt] at (2.03,.87) {\(w_J\)};
    \node[right,inner sep=2pt] at (2.47,.72) {\scriptsize \(U\ge c h_n\)};
    \fill (2.55,1.6) circle (1.6pt);
    \node[below right,inner sep=2pt] at (2.55,1.6) {\(q_J\)};
    \node at (.45,.37) {\(\Omega\)};
    \node[above left,inner sep=2pt] at (5.1,1.43) {\(\Gamma\)};
  \end{scope}
\end{tikzpicture}
\caption{At level \(n\), the point \(z_J\) lies at depth \(h_n\) in
the disk. The marked point \(e(t_J^*)\), with \(t_J^*\in E\), maps to
\(q_J\in\Gamma\). In the image, rays from \(q_J\) meet the shaded
disk where \(U\ge c h_n\), at distance comparable to \(R_J\).
For large \(n\), \(U=0\) on \(\Gamma\cap B_J\). Both panels are schematic.}
\label{fig:counterexample-scales}
\end{figure}

\paragraph{The energy on one ball.}
Seen from \(q_J\), the disk where \(U\gtrsim h_n\) subtends an
angle bounded below independently of \(J\). Indeed, its radius and
its distance from \(q_J\) are both comparable to \(R_J\).
Follow any ray in this angle to a point of the disk. On the segment
after its last contact with \(\Gamma\), the value of \(U\) changes
from zero to at least \(ch_n\). In polar coordinates
\(w=q_J+t e^{i\theta}\) one has \(\delta(w)\le t\). The fundamental
theorem of calculus and Cauchy--Schwarz therefore give
\[
 (ch_n)^2 \le
 \left(\int_0^{CR_J}t^{v-1}\,dt\right)
 \left(\int_{\{t:\ w\in B_J\cap\Omega,\ t>0\}}
              |\nabla U(w)|^2\delta(w)^{-v}\,t\,dt\right).
\]
At the boundary endpoint we take the limit from inside, using
continuity of \(U\). The first factor is \((CR_J)^v/v\).
Integrating the second factor over these directions gives
\[
 \int_{\Omega\cap B_J}|\nabla U|^2\delta^{-v}\,dA
       \gtrsim h_n^2 R_J^{-v}.
\]

\paragraph{Summing one generation.}
The balls \(B_J\) at a given generation have bounded overlap.
Indeed, inverse quasisymmetry, using \(q_J,w_J\) as a comparison
pair, puts \(\Phi^{-1}(B_J)\) inside
\(B(e(t_J^*),C'h_n)\). The marked angles belong to the middle halves
of distinct intervals of length \(h_n\), so their separation is
at least \(h_n/2\). Thus the overlap bound is independent of \(n\).
Using \(R_J\lesssim h_n\eta^n\) and \(h_n=h_0\ell^n\), we obtain
\[
 \int_\Omega|\nabla U|^2\delta^{-v}\,dA
 \gtrsim \sum_{J\ {\rm at\ level}\ n} h_n^2 R_J^{-v}
 \gtrsim M^n h_n^{2-v}\eta^{-nv}
 =h_0^{2-v}Q^n .
\]
Since \(Q>1\), the energy is infinite. This proves failure at
\(s=49/50\) with the smooth competitor \(G\).

Finally, on a chord-arc domain Theorem~\ref{thm:weighted} gives
\eqref{eq:AD} at \((p,s)\) if and only if it holds at \((p',1-s)\).
At \(p=2\) this carries the failure to \(s=1/50\) on the same
domain. At either exponent an upper trace estimate would imply
\eqref{eq:AD} by \eqref{eq:quotient}. Hence the upper trace estimate
fails at both exponents.
\end{proof}

\subsection{Verification of the digit choice}\label{sec:cx-digits}

\begin{proof}[Proof of Lemma~\ref{lem:cx-digits}]
For digit \(j\), let \(c_j=\cos(2\pi(j+1/2)/b)\), its midpoint
cosine, and put \(Z=b^{-1}\sum_{j=0}^{b-1}e^{-vc_j}\).
The midpoint cosines occur in opposite pairs. Their second and
fourth moments are \(1/2\) and \(3/8\), by the double-angle formula
and the sum of the roots of unity. The first three even terms of
the exponential series now give
\[
 Z\ge 1+\frac{v^2}{4}+\frac{v^4}{64}=1.24367104,
 \qquad \log Z-\frac{v\pi}{b}>0.1879>(1-v)\log b .
\]
This strict inequality is the only numerical property we need.

Take all words \(\omega=(j_1,\ldots,j_N)\) starting with \(j_1=b/2\),
so their intervals lie in the middle half of the parent. Write
\(S_\omega=-\sum_{i=1}^N c_{j_i}\). Summing over the free digits gives
\[
 \sum_{\omega}e^{vS_\omega}=e^{-vc_{b/2}}(bZ)^{N-1}.
\]
Group the words according to the integer part of \(S_\omega\).
There are at most \(2N+1\) groups. Some group \(k\le S_\omega<k+1\),
containing \(M\) words, therefore satisfies
\[
 M e^{vk}\ge \frac{e^{-v}e^{-vc_{b/2}}(bZ)^{N-1}}{2N+1}.
\]
Keep this group and set \(\eta=\exp(-k+N\pi/b)\).
For \(t\) in one of its intervals, the fractional part of \(b^it\)
has first digit \(j_{i+1}\), so \(\cos(2\pi b^it)\) differs from
\(c_{j_{i+1}}\) by at most \(\pi/b\). Summation gives
\(\sum_{i=0}^{N-1}\cos(2\pi b^it)\le\log\eta\), also at the endpoints
by continuity. Moreover,
\[
 Q\ge \frac{c}{2N+1}
       \left(\frac{Z e^{-v\pi/b}}{b^{\,1-v}}\right)^N
       \longrightarrow\infty .
\]
For large \(N\) we have \(Q>1\). Since \(M\ell\le1\), this gives
\(\eta<\ell^{(1-v)/v}\), so \(\eta\) can be made arbitrarily small.
\end{proof}

\FloatBarrier

\section{The remaining range for chord-arc curves}
Combining Theorem~\ref{thm:band} with the bounded domain constructed
in Theorem~\ref{thm:strict}, we obtain
\[
 \{(x,s)\in(0,1)^2:L(x)\le s\le U(x)\}
 \ \subseteq\ \mathcal R_{\rm ca}
 \ \subsetneq\ \mathcal R_{\rm rad}.
\]
This proves Main Theorem~\ref{main:interior}. Already at \(p=2\)
there is a gap between the upper sufficient value
\(\sqrt2-1/2\) and the value \(49/50\) at which our example gives
failure. The corresponding gap below \(1/2\) follows by duality.
Determining the exact range requires control of the moments in
\eqref{eq:orbit} on all changes of base point of a given chord-arc
domain. The distinction in \eqref{eq:disk-family} explains why the
spectrum of bounded maps, although it yields
Proposition~\ref{prop:single}, does not by itself settle this question.

\medskip
\noindent\textbf{Acknowledgments.}
This research was supported by the National Natural Science Foundation
of China (Grant Nos.~12271218 and 12571083).

\end{document}